\documentclass[11pt,reqno]{amsart}
\usepackage[a4paper,hmargin=29mm,top=27mm,bottom=25mm]{geometry}
\usepackage{amssymb,booktabs}
\usepackage[hidelinks]{hyperref}
\hypersetup{pdftitle={A sharp Zhang projection inequality for centrally symmetric convex bodies}}
\numberwithin{equation}{section}
\newtheorem{theorem}{Theorem}[section]
\newtheorem{lemma}[theorem]{Lemma}
\newtheorem{proposition}[theorem]{Proposition}
\newcommand{\R}{\mathbb R}
\newcommand{\E}{\mathbb E}
\newcommand{\dd}{\,\mathrm d}

\newcommand{\Var}{\operatorname{Var}}

\newcommand{\sgn}{\operatorname{sgn}}

\newcommand{\Z}{\mathcal Z_n}

\allowdisplaybreaks[2]
\title[A symmetric Zhang projection inequality]{A sharp Zhang projection inequality for centrally symmetric convex bodies}
\author[A.-J. Li]{Ai-Jun Li}
\address[A.-J. Li]{School of Science, Zhejiang University of Science and Technology, Hangzhou 310023, China}
\email{liaijun72@163.com}
\author[Q. Huang]{Qingzhong Huang}
\address[Q. Huang]{College of Data Science, Jiaxing University, Jiaxing 314001, China}
\email{hqz376560571@163.com}
\date{}
\begin{document}
\begin{abstract}
Among centrally symmetric convex bodies of given volume in $\mathbb{R}^n$, we show
that the volume of the polar projection body is minimized precisely by
parallelotopes. More explicitly, if $\Pi K$ is the projection body of $K$,
then $|K|^{n-1}|(\Pi K)^\circ|\ge 2^n/n!$. In a position in which the
surface area measure is isotropic after normalization, we obtain a lower
bound for the logarithmic deficit in terms of the angles between pairs of
outer normals. The proof uses two Gaussian transport estimates. A
sum-of-squares identity for commutators of orthogonal projections controls
their error term. The remaining one-variable inequality is verified by
rational interval bounds.
\end{abstract}

\thanks{The first author was supported by NSFC (Grant No.~12571146 and 12231006). The second author was supported by NSFC (Grant No.~11701219) and the Qin Shen Scholar Program of Jiaxing University.}
\maketitle

\section{Introduction}
Let $K$ be a convex body (i.e., a compact convex set with nonempty interior) in the $n$-dimensional Euclidean space $\R^n$, and let $K|u^\perp$ denote its
orthogonal projection onto the hyperplane perpendicular to the unit vector
$u$. The projection body $\Pi K$ is the origin-symmetric convex body whose
support function is given by
\[
 h_{\Pi K}(u)=\operatorname{vol}_{n-1}(K|u^\perp).
\]
Here  $\operatorname{vol}_{n-1}(\cdot)$ denotes the $(n-1)$-dimensional
volume. We write $|K|$ for $n$-dimensional volume and
$L^\circ=\{x:h_L(x)\le1\}$ for the polar of a convex body $L$ in $\mathbb{R}^n$ containing the
origin in its interior. Since the radial function of $(\Pi K)^\circ$ is
the reciprocal of $h_{\Pi K}$, its volume can be written as
\[
 |(\Pi K)^\circ|=\frac1n\int_{S^{n-1}}h_{\Pi K}(u)^{-n}\dd u,
\]
where $\dd u$ is spherical area measure. Thus directions in which $K$ has
a small projection make a larger contribution to this integral. Under
an invertible linear transformation $A$, the projection body transforms
according to $\Pi(AK)=|\det A|A^{-T}\Pi K$. where $A^{-T}$ denotes the transpose of the inverse of \(A\). Consequently
$|K|^{n-1}|(\Pi K)^\circ|$ is invariant under nonsingular affine
transformations. For background on projection bodies and their relation
to geometric tomography, see Gardner \cite{gardner} and Schneider
\cite{schneider}.

The classical projection inequalities of Petty \cite{petty71} and Zhang
\cite{zhang} give the upper and lower bounds, respectively, for this
affine invariant. If $\omega_j$ denotes the volume of the Euclidean unit
ball in $\R^j$, then these inequalities read
\begin{equation}\label{classical}
 \frac{1}{n^n}\binom{2n}{n}\le |K|^{n-1}|(\Pi K)^\circ|
 \le\left(\frac{\omega_n}{\omega_{n-1}}\right)^n .
\end{equation}
Equality on the right characterizes ellipsoids, and equality on the left
characterizes simplices. Zhang obtained the lower bound by considering
the projection of the set of chords parallel to $u$ whose lengths exceed
a prescribed value. 
Gardner and Zhang \cite{gz} subsequently placed the inequality in a
family of inclusions for radial mean bodies. The radial $n$th mean body has the same volume as $K$. At the endpoint
$p\downarrow-1$, a suitable normalization of the radial $p$th mean body
converges to a multiple of $(\Pi K)^\circ$. Comparing their volumes
gives the lower bound in \eqref{classical}. B\"or\"oczky \cite{ZP14}
showed that a body for which this bound is nearly
attained must be close to a simplex in Banach--Mazur distance. Several developments of the classical inequality can be understood
from the covariogram $g_K(x)=|K\cap(K+x)|$, which  connects Zhang’s projection inequality with the Rogers–Shephard inequality for the difference body; see \cite{gz,ZP58}.
The intermediate level sets lead
to the convolution-body inequalities of Alonso-Gutiérrez, Jiménez,
and Villa \cite{ZP15}. Alonso-Gutiérrez, Bernués, and González Merino \cite{ZP22} also established a Zhang
inequality for log-concave functions. They  subsequently gave
another proof based on an extension of Berwald's inequality \cite{ZP19}.
Haddad, Langharst, Putterman, Roysdon and Ye \cite{ZP27} established
higher-order Petty and Zhang inequalities in which the translation
parameter belongs to $(\R^n)^m$. Taking $m=1$ recovers the classical
result on $\R^n$. On the lattice, counting
points in place of measuring volume leads to discrete versions for
convex bodies \cite{ZP29} and for functions \cite{ZP34}.
Haddad and Ludwig \cite{ZP26} constructed fractional polar
projection bodies and recovered the classical Zhang lower bound by
passage to the limit.

On the upper-bound side of \eqref{classical}, Petty's centroid surfaces
\cite{ZP39}, Lutwak's mixed projection inequalities \cite{ZP40}, and
the $L_p$ and Orlicz Petty projection inequalities of Lutwak, Yang, and Zhang
\cite{lyz,LYZ10} relate the projection inequality to other affine
isoperimetric inequalities. The corresponding  affine $L_p$ Sobolev inequalities due to Lutwak, Yang, and Zhang \cite{LYZSharp} (building on earlier work  of Zhang \cite{ZP48}) provide an analytic application of the $L_p$ Petty projection inequality.
Other ways to
compare projection data use cosine transforms on Grassmannians
\cite{ZP44} and sine transforms of isotropic measures \cite{ZP62}. Replacing volume by a measure leads to the projection inequalities  \cite{ZP23} and Gaussian projection inequalities
\cite{ZP53}.

Since every ellipsoid is centrally symmetric, the upper bound in \eqref{classical} remains sharp among centrally symmetric convex bodies.
For the lower bound, however, no simplex in dimension $n\ge2$ is centrally
symmetric. To see what constant one might expect, take $Q=[-1,1]^n$.
Cauchy's projection formula gives
$h_{\Pi Q}(x)=2^{n-1}\sum_{i=1}^n|x_i|$. Thus $(\Pi Q)^\circ$ is a
dilate of the cross-polytope, and $|Q|^{n-1}|(\Pi Q)^\circ|=2^n/n!$.
Martini and Mustafaev \cite[\S4, Problem~1]{ZP04} asked for the least
value of this functional on centrally symmetric bodies and attributed
the conjectured minimum at parallelotopes to Makai and Martini
\cite{ZP01}. There is also an implication for surface area.
Giannopoulos and Papadimitrakis \cite[p.~8, following (3.11)]{gp}
observed that the conjectured minimum implies Ball's symmetric reverse
isoperimetric inequality \cite{ball}.

Lutwak, Yang, and Zhang \cite{ZP03} introduced the $\mathrm{SL}(n)$-invariant
cone-volume functional $U(P)$ for polytopes containing the origin in
their interiors. It is formed from the volumes of cones over facets
whose outer normals are linearly independent. Their Theorem~4.8 gives
a sharp inequality involving $U(P)$ and $|(\Pi P)^\circ|$ for
origin-symmetric polytopes, with equality precisely for parallelotopes.
As a consequence, they obtained the volume estimate
\cite[Corollary~4.9]{ZP03}
\[
 |K|^{n-1}|(\Pi K)^\circ|\ge \frac{2^n}{\sqrt{n^n n!}}
\]
for every centrally symmetric convex body $K$. The right-hand side is
$\sqrt{n!/n^n}$ times the value at a parallelotope. 
The main purpose of this paper is to obtain the conjectured constant
and to characterize the equality cases. We use the term parallelotope
for a nonsingular affine image of the cube.

\begin{theorem}\label{main}
Let $n\ge2$ and let $K$ be a centrally symmetric convex body in $\R^n$
with nonempty interior. Then
\begin{equation}\label{sharp}
                  |K|^{n-1}|(\Pi K)^\circ|\ge \frac{2^n}{n!},
\end{equation}
with equality if and only if $K$ is a parallelotope.
\end{theorem}


The planar case explains one reason for expecting a parallelotope.
Translate the center of $K$ to the origin, and let $R$ be a rotation
through a right angle. Since the length of $K|u^\perp$ is $2h_K(Ru)$, we have
\(\Pi K=2R^{-1}K\). Consequently,
\[
 |K|\,|(\Pi K)^\circ|=\tfrac14|K|\,|K^\circ|.
\]
Thus the lower bound $2$ is precisely Mahler's planar volume-product
inequality \cite{mahler}. Lin \cite{ZP05} gave the bound in the form
of the reverse Petty projection inequality and observed that a
parallelogram attains it. Uniqueness follows from Reisner's equality
condition for zonoids \cite{reisner}, since every centrally symmetric
planar convex body is a zonoid. B\"or\"oczky, Makai, Meyer, and Reisner
\cite{bmmr} also obtained a quantitative form of the planar result.
In dimension three, Theorem~\ref{main} gives the sharp lower bound \(4/3\) for centrally symmetric convex bodies. For comparison, Zhang’s inequality gives the lower bound \(20/27\) for arbitrary convex bodies in \(\mathbb{R}^3\).

We shall establish a more precise estimate. Write $S_K$ for the surface
area measure of $K$ and $P_u=uu^{T}$ for orthogonal projection
onto $\R u$. The position used below is a scaled form of
Petty's minimal surface area position \cite{petty61,gp}.
 Let
\[
\Z(K)=\frac{n!}{2^n}|K|^{n-1}|(\Pi K)^\circ|.
\]
Since $\mathcal Z_n$ is invariant under nonsingular affine
transformations, we may place $K$ in a position where
$\sigma=S_K/|K|$ is isotropic, that is,
$\int_{S^{n-1}}P_u\,d\sigma(u)=I_n$. In this position we prove that
\begin{equation}\label{deficit}
 \log\Z(K)\ge\frac1{10000}
 \int_{S^{n-1}}\int_{S^{n-1}}
 (u\cdot v)^2\bigl(1-(u\cdot v)^2\bigr)\dd\sigma(u)\dd\sigma(v).
\end{equation}
Since the right-hand side of \eqref{deficit} is nonnegative, this estimate gives the inequality in Theorem~\ref{main}. The integrand vanishes precisely when the two normal lines coincide or
are perpendicular. This accounts for the equality condition in
Theorem~\ref{main}. The numerical coefficient in \eqref{deficit} is
sufficient for this purpose. Its optimal value is a separate question.

To explain the proof of \eqref{deficit}, put $H(x)=\int|u\cdot x|\dd\sigma(u)$. 
The exponential integral $$J=\int_{\R^n}e^{-H(x)}\dd x$$ equals
$|K|\Z(K)$, so it suffices to compare $J$ with $|K|$. At the cube
the normal lines are coordinate axes. In that case $e^{-H}$ factors
into one-dimensional Laplace densities up to normalization, and the
comparison is exact. For a general even isotropic measure, the linear
forms $u\cdot x$ are coupled. We keep track of the angle between each pair
of forms in both estimates. Transport arguments for isotropic
decompositions occur in Barthe's work on the reverse Brascamp--Lieb
inequality \cite{barthe}, and quantitative estimates for even isotropic
measures and their $L_p$ zonoids were obtained by B\"or\"oczky, Fodor, and
Hug \cite{bfh}. Here the same area measure determines both the volume
term and the integral to which it is compared. 

Section~\ref{sec:volume} estimates $|K|$ by transporting Gaussian measure
to the uniform probability measure on $K$. In Section~\ref{sec:entropy}
we use the one-dimensional Gaussian-to-Laplace transport $T$ to construct
the map $F$ and obtain a lower bound for $J$. For a fixed normal $u$,
the signs of $u\cdot F(G)$ and $u\cdot G$ may differ.
Section~\ref{sec:comm} estimates the resulting loss by separating the
linear part of $y\mapsto u\cdot F(y)$ on $u^\perp$. We control this
linear part by a commutator estimate for the projections $P_u$.
Section~\ref{sec:end}
combines the estimates and proves the equality characterization. Only
one scalar inequality in the sine of the angle requires computation.
Appendix~\ref{audit} gives the rational bounds and the accompanying
verification procedure.

\section{Isotropic surface area measure and the volume bound}\label{sec:volume}
We translate the center of symmetry to the origin. Throughout, $G$ is a
standard Gaussian vector in $\R^n$, $X$ is a standard real Gaussian,
and $k=\E|X|=\sqrt{2/\pi}$.

\begin{lemma}\label{pos}
There is a linear image of $K$, again denoted by $K$, such that
$\sigma=S_K/|K|$ satisfies
\[
 \int P_u\dd\sigma(u)=I_n,\qquad \int\dd\sigma=\int h_K\dd\sigma=n .
\]
In this position, $J=|K|\Z(K)$.
\end{lemma}
\begin{proof}
Let
\[
F(T)=\int_{S^{n-1}}|Tu|\,d\sigma_0(u),
\qquad \sigma_0=\frac{S_{K_0}}{|K_0|},
\]
for the original body $K_0$, where \(T\) ranges over matrices with determinant one. By Cauchy’s projection formula,
\[
\int_{S^{n-1}}|u\cdot v|\,d\sigma_0(u)
=\frac{2}{|K_0|}\,|K_0|v^\perp|_{n-1}>0
\]
for every \(v\in S^{n-1}\). Since the left-hand side is continuous in \(v\), its minimum over the sphere is positive. Denote this minimum by \(c_0\).
Let \(v\) be a right singular vector of \(T\) corresponding to its largest singular value \(\|T\|\). Then
\[
|Tu|\ge \|T\|\,|u\cdot v|,
\]
and consequently
\[
F(T)\ge c_0\|T\|.
\]
Thus the sublevel sets of \(F\) are bounded. They are also closed, and hence compact. Therefore \(F\) attains its minimum on the set of matrices with determinant one.

Let \(T\) be a minimizer. For every symmetric traceless matrix \(D\), the matrices
\[
T_t=e^{tD}T
\]
have determinant one. Differentiating \(F(T_t)\) at \(t=0\), we obtain
\[
\begin{aligned}
	0
	&=\left.\frac{d}{dt}F(e^{tD}T)\right|_{t=0}\\
	&=\int_{S^{n-1}}\frac{(Tu)^{T}D(Tu)}{|Tu|}
	\,d\sigma_0(u)\\
	&=\operatorname{tr}\!\left(
	D\int_{S^{n-1}}|Tu|P_{Tu/|Tu|}\,d\sigma_0(u)
	\right).
\end{aligned}
\]
Since this holds for every symmetric traceless matrix \(D\), there exists \(\lambda>0\) such that
\[
\int_{S^{n-1}}|Tu|P_{Tu/|Tu|}\,d\sigma_0(u)=\lambda I_n.
\]
Replacing \(T\) by \(\lambda^{-1}T\), we may assume that the integral equals \(I_n\).

Now put \(K=T^{-T}K_0\). By the transformation law for surface area measure, for every continuous function \(\varphi\) on \(S^{n-1}\),
\[
\int_{S^{n-1}}\varphi(v)\,
d\!\left(\frac{S_K}{|K|}\right)(v)
=
\int_{S^{n-1}}
\varphi\!\left(\frac{Tu}{|Tu|}\right)|Tu|\,d\sigma_0(u).
\]
Taking \(\varphi(v)=P_v\) shows that \(\sigma=S_K/|K|\) is isotropic:
\[
\int_{S^{n-1}}P_v\,d\sigma(v)=I_n.
\]
Finally, taking traces and using \(\operatorname{tr}P_v=1\), we obtain
\[
\int_{S^{n-1}}d\sigma=n.
\]
Minkowski’s integral formula gives
\[
\int_{S^{n-1}}h_K(v)\,dS_K(v)=n|K|,
\]
and therefore
\[
\int_{S^{n-1}}h_K(v)\,d\sigma(v)=n.
\]

Finally $H=2h_{\Pi K}/|K|$ by Cauchy's formula, so
$\{H\le t\}=t(|K|/2)(\Pi K)^\circ$ for $t>0$. Integration of the
sublevel volumes gives
\[
 J=\int_0^\infty e^{-t}|\{H\le t\}|\dd t
   =n!(|K|/2)^n|(\Pi K)^\circ|.\qedhere
\]
\end{proof}

In what follows $\iint$ denotes integration against
$\dd\sigma(u)\dd\sigma(v)$ on $S^{n-1}\times S^{n-1}$. Write
\[
 r=|u\cdot v|,\qquad b=\sqrt{1-r^2},\qquad B=\iint r^2b^2.
\]
In particular, $\int (u\cdot v)^2\dd\sigma(v)=1$ for each unit $u$,
and $\iint r^2=n$.

\begin{lemma}\label{det}
Let $w$ be measurable with $1\le w\le M<\infty$ and set
$\psi(t)=t-1+e^{-t}$. Then
\begin{equation}\label{detineq}
 \log\det\int wP_u\dd\sigma(u)-\int\log w\dd\sigma
 \ge \frac12\iint r^2\psi\bigl(|\log w(u)-\log w(v)|\bigr).
\end{equation}
\end{lemma}
\begin{proof}
	
Put
\[
M_l=\int\min\{w,l\}P_u\,d\sigma(u),\qquad
\Phi(l)=\log\det M_l-\int\log\min\{w,l\}\,d\sigma.
\]
By isotropy, $\Phi(1)=0$. Moreover, $\Phi$ is absolutely continuous in
$\log l$, and for almost every $l$,
\[
\frac{d\Phi(l)}{d\log l}
=\int_{\{w(u)>l\}}
u^{T}(lM_l^{-1}-I_n)u\,d\sigma(u).
\]
Since $I_n\le M_l\le lI_n$, comparison of eigenvalues gives
\[
lM_l^{-1}-I_n\ge I_n-\frac{M_l}{l}
=\int_{\{w(v)<l\}}
\left(1-\frac{w(v)}l\right)P_v\,d\sigma(v).
\]
Consequently,
\begin{equation}\label{e-1}
	\frac{d\Phi(l)}{d\log l}
\ge\iint_{\{w(v)<l<w(u)\}}
r^2\left(1-\frac{w(v)}l\right)
\,d\sigma(u)\,d\sigma(v).
\end{equation}
For $w(v)<w(u)$,
\[
\int_{w(v)}^{w(u)}
\left(1-\frac{w(v)}l\right)\frac{dl}{l}
=\psi\!\left(\log\frac{w(u)}{w(v)}\right).
\]
The integrand in \eqref{e-1} is nonnegative. Integrating from
$1$ to $M$ with respect to $dl/l$ and applying Fubini's theorem, we
may change the order of integration. Since \(\Phi(1)=0\) and \(\min\{w,M\}=w\), this gives
\[
\Phi(M)\ge
\iint_{\{w(v)<w(u)\}}
r^2\psi\!\left(\log\frac{w(u)}{w(v)}\right)
\,d\sigma(u)\,d\sigma(v).
\]
Finally, interchanging \(u\) and \(v\) gives the same contribution on the set \(w(u)<w(v)\). The contribution from \(w(u)=w(v)\) is zero. Therefore
\[
\log\det\int wP_u\,d\sigma(u)-\int\log w\,d\sigma
\ge
\frac12\iint r^2
\psi\bigl(|\log w(u)-\log w(v)|\bigr)
\,d\sigma(u)\,d\sigma(v),
\]
which is \(\eqref{detineq}\).
\end{proof}

\begin{proposition}\label{vol}
For independent standard Gaussians $X_1,X_2$, set
$q(b)=\tfrac12\E\psi(b|X_1X_2|)$. Then
\[
 \log(2^n/|K|)\ge\iint r^2q(b),\qquad
 D_0(r):=r(1+q(b))=\frac r2+\frac{rb+\arcsin r}{\pi}.
\]
\end{proposition}
\begin{proof}
Let $T_0=\nabla\Phi$ be the Brenier map from Gaussian probability to
uniform probability on $K$ \cite{brenier}, and let $A$ be the density of
the absolutely continuous part of $D^2\Phi$. The change-of-variables
formula gives
\[
\det A(x)=|K|(2\pi)^{-n/2}e^{-|x|^2/2}
\quad\text{for a.e. }x;
\]
see \cite[p.~310, following (8)]{cnv}.

For $l>1$, set $w_l(t)=\min\{e^{t^2/2},l\}$ and
$f_l(t)=tw_l(t)-w_l'(t)$. Apart from the truncation points,
$f_l(t)=lt$ when $|t|>\sqrt{2\log l}$ and is zero otherwise. Hence
Gaussian tail integration gives $\E|f_l(X)|=k$. Put
\[
M_l(G)=\int w_l(u\cdot G)P_u\,d\sigma(u).
\]
Since $K=-K$, we have $|u\cdot T_0|\le h_K(u)$ almost everywhere.
Gaussian integration by parts and the nonnegativity of the singular part
of $\partial_{uu}\Phi$ yield
\[
nk\ge
\int\E[f_l(u\cdot G)\,u\cdot T_0(G)]\,d\sigma(u)
\ge\E\operatorname{tr}(M_l(G)A(G)).
\]
To justify the integration by parts, first use a nonnegative smooth cutoff
equal to one on the ball of radius $R$, with gradient bounded by
$O(R^{-1})$, and approximate the Lipschitz weight by convolution. The
cutoff error tends to zero because $T_0$ is essentially bounded. Fatou's
lemma applied to the absolutely continuous part gives the second
inequality. Thus the argument also applies to polytopes.

The arithmetic--geometric mean inequality, followed by Jensen's
inequality, gives
\[
k\ge
\exp\left(\frac{\E\log\det M_l+\E\log\det A}{n}\right).
\]
By the Jacobian formula,
\[
\E\log\det A
=\log|K|-\frac n2\log(2\pi e).
\]

Let $l\to\infty$. Since $0\le\log\det M_l\le n|G|^2/2$, dominated
convergence applies. For fixed $G$, put
$w(u)=e^{(u\cdot G)^2/2}$ and
$M(G)=\int w(u)P_u\,d\sigma(u)=\lim_{l\to\infty}M_l(G)$. This weight is bounded, and isotropy gives
\[
\E\int\log w\,d\sigma=\frac n2.
\]
For fixed $u,v$, the difference
$\bigl((u\cdot G)^2-(v\cdot G)^2\bigr)/2$ has the same distribution as
$bX_1X_2$. Indeed, it is the product of the independent Gaussian variables
$(u+v)\cdot G/\sqrt2$ and $(u-v)\cdot G/\sqrt2$. Lemma~\ref{det} therefore
yields
\[
\E\log\det M\ge
\frac n2+\iint r^2q(b).
\]
Substituting this bound above and using $k\sqrt{2\pi}=2$, we obtain
\[
\log(2^n/|K|)\ge\iint r^2q(b).
\]

Finally, $\E|X_1X_2|=2/\pi$. Polar coordinates in the first quadrant,
followed by $t=\tan\theta$, give
\[
\E e^{-b|X_1X_2|}
=\frac2\pi\int_0^\infty\frac{dt}{t^2+2bt+1}
=\frac2\pi\frac{\arccos b}{\sqrt{1-b^2}}.
\]
Since $\psi(t)=t-1+e^{-t}$ and $r=\sqrt{1-b^2}$, it follows that
\[
q(b)=\frac b\pi-\frac12+\frac{\arcsin r}{\pi r}.
\]
The endpoint values are understood by continuity. Thus
\[
D_0(r)=r(1+q(b))
=\frac r2+\frac{rb+\arcsin r}{\pi}.	
\]	
\end{proof}

\section{A lower bound for the brightness integral}\label{sec:entropy}
Let $\phi$ and $\overline\Phi$ denote the standard normal density and its
upper tail, respectively. For $t\ge0$ define the hazard rate
$h(t)=\phi(t)/\overline\Phi(t)$, and put
\[
 T(z)=-\sgn(z)\log(2\overline\Phi(|z|)),\qquad a(b)=\E h(b|X|).
\]
The increasing odd map $T$ sends $X$ to the Laplace law with density
$e^{-|z|}/2$, and $T'(z)=h(|z|)$. We shall need
\begin{equation}\label{hazard}
\begin{gathered}
 h(0)=k,\qquad h'(t)=h(t)(h(t)-t)=1-\Var(X\mid X>t),\\
 0<h'(t)<1,\qquad 0\le h''(t)\le k .
\end{gathered}
\end{equation}
Indeed, Gaussian integration by parts gives
$h(t)=\E[X\mid X>t]$ and $\E[X^2\mid X>t]=1+th(t)$. In particular,
$h$ is increasing. If $p$ is the survival function of $X-t$ conditional
on $X>t$, then its hazard rate $h(t+\cdot)$ is increasing, so
$p(x+y)\le p(x)p(y)$ for $x,y\ge0$. Integrating over the quadrant gives
$\E[(X-t)^2\mid X>t]\le2(h(t)-t)^2$. Thus
$\Var(X\mid X>t)\le(h(t)-t)^2$. Differentiation now gives
\[
 h''=h\bigl((h-t)^2-\Var(X\mid X>t)\bigr)\ge0 .
\]
Also $h''=h'(h-t)+h(h'-1)\le h'(h-t)\le k$, since $h(t)-t$ decreases
from $k$. In particular $a$ is increasing and convex, and $a'(b)\le k$.

Let $C=6/5$, and write $f(z)=\min\{\log(h(|z|)/k),C\}$ and
$p_C=\psi(C)/C^2$. The value of \(C\) is chosen so that the estimates for \(S(r)\) in Appendix~\ref{audit} are sufficient for the angular inequality. For the probabilists' Hermite polynomials $H_j$, set
\[
\begin{gathered}
 V=\Var(f(X)),\qquad A_j=\frac{(\E[f(X)H_j(X)])^2}{j!},\\
 S(r)=p_C\bigl(V+(V-A_2)r^2+(V-A_2-A_4)r^4\bigr).
\end{gathered}
\]

\begin{lemma}\label{entropy}
For $F(x)=\int uT(u\cdot x)\dd\sigma(u)$ one has
\begin{equation}\label{entropybound}
 \log(J/2^n)\ge n+\iint r^2b^2S(r)-\E H(F(G)).
\end{equation}
\end{lemma}
\begin{proof}
The argument first estimates the determinant of \(DF\), and then uses this estimate to obtain a lower bound for \(J\).
Since \(T'(t)=h(|t|)\) and \(h(t)\ge h(0)=k\), isotropy gives
\[
DF(x)=\int h(|u\cdot x|)P_u\,d\sigma(u)\ge kI_n.
\]
Thus $F$ is strongly monotone and injective. Moreover, $F(0)=0$
and $|F(x)|\ge k|x|$, so $F$ is proper. Since $DF$ is nonsingular,
the inverse function theorem shows that the image of $F$ is open; properness
makes it closed. Hence $F$ is a diffeomorphism of $\mathbb R^n$ onto itself.
The bounds on $h$ in \eqref{hazard} ensure that the expectations below are
finite and justify the entropy change-of-variables formula.

Apply Lemma~\ref{det} to the weight \(u\mapsto h(|u\cdot G|)/k\). Since \(\sigma(S^{n-1})=n\) and \(u\cdot G\) is a standard Gaussian variable for every unit vector \(u\), taking expectations gives
\[
\begin{aligned}
	&\E\log\det DF(G)-n\E\log h(|X|)\\
	&\quad\ge \frac12\iint r^2\,
	\E\psi\!\left(
	\left|\log\frac{h(|u\cdot G|)}k
	-\log\frac{h(|v\cdot G|)}k\right|
	\right)d\sigma(u)\,d\sigma(v).
\end{aligned}
\]
Recall that \(f(z)=\min\{\log(h(|z|)/k),C\}\). Truncation decreases the distance between two values, and
\[
\psi(t)\ge p_Ct^2\qquad(0\le t\le C).
\]
Therefore, if \((X,Y)\) is a standard Gaussian pair with correlation \(r=|u\cdot v|\), the right-hand side is bounded below by
\[
\frac{p_C}{2}\iint r^2\,\E(f(X)-f(Y))^2
=\;p_C\iint r^2\bigl(V-\operatorname{Cov}(f(X),f(Y))\bigr).
\]
We may take the absolute value of the correlation because \(f\) is even.

Expand \(f\) in Hermite polynomials. Since \(f\) is even, only even degrees occur, and Hermite orthogonality gives
\[
V-\operatorname{Cov}(f(X),f(Y))
=\sum_{\substack{j\ge2\\ j\ \mathrm{even}}}A_j(1-r^j).
\]
For each even \(j\ge2\),
\[
1-r^j=(1-r^2)(1+r^2+\cdots+r^{j-2}).
\]
Keeping the constant, quadratic and quartic terms in these sums, and using \(1-r^2=b^2\), we obtain
\[
p_C\bigl(V-\operatorname{Cov}(f(X),f(Y))\bigr)
\ge b^2S(r).
\]
Consequently,
\[
\E\log\det DF(G)-n\E\log h(|X|)
\ge\iint r^2b^2S(r).
\]
We now turn this determinant estimate into an estimate for \(J\). The map \(T\) sends a standard Gaussian variable to the Laplace law with density \(e^{-|t|}/2\). The entropy change-of-variables formula therefore gives
\[
\operatorname{Ent}(X)+\E\log h(|X|)=1+\log2.
\]
Similarly,
\[
\operatorname{Ent}(F(G))
=\operatorname{Ent}(G)+\E\log\det DF(G).
\]
Since \(\operatorname{Ent}(G)=n\operatorname{Ent}(X)\), the determinant estimate implies
\[
\operatorname{Ent}(F(G))
\ge n(1+\log2)+\iint r^2b^2S(r).
\]
Finally, compare the density of \(F(G)\) with the probability density \(e^{-H}/J\). The nonnegativity of their relative entropy gives
\[
\log J\ge \operatorname{Ent}(F(G))-\E H(F(G)).
\]
Combining the last two inequalities and subtracting \(n\log2\), we arrive at
\[
\log(J/2^n)
\ge n+\iint r^2b^2S(r)-\E H(F(G)),
\]
which is \eqref{entropybound}.	
\end{proof}

\section{Normal slices and a commutator estimate}\label{sec:comm}

For a standard Gaussian pair $(X,Y)$ of signed correlation $s$, set
$m(s)=\E[\sgn(X)T(Y)]$. The function $m$ is odd, $m(0)=0$ and
$m(1)=\E|T(X)|=1$. For $0<r<1$ one has
\begin{equation}\label{price}
                         m'(r)=k\,a(\sqrt{1-r^2}).
\end{equation}
Indeed the bivariate density $p_r$ satisfies
$\partial_r p_r=\partial_x\partial_y p_r$. Integrating by parts in both
variables, using the distributional derivative $2\delta_0$ of $\sgn$
and the conditional law of $Y$ given $X=0$, yields
$m'(r)=2\phi(0)\E h(b|X|)$. The Gaussian tails justify differentiation
and integration by parts on compact subintervals of $(-1,1)$.

\begin{lemma}\label{energy}
Let $L(u)=\int (u\cdot v)a(b)(I_n-P_u)v\dd\sigma(v)$. Then
\[
 \E H(F(G))\le \iint r m(r)+\frac12\int |L(u)|^2\dd\sigma(u)
                     +\frac16\iint r^2\Var(h(b|X|)).
\]
\end{lemma}
\begin{proof}
Fix $u\in S^{n-1}$ and write $G=zu+y$, where $z$ and $y$ are independent
standard Gaussians on $\mathbb R$ and $u^\perp$, respectively. Set
$w_y(z)=u\cdot F(zu+y)$. Since $DF\ge kI_n$, we have $w_y'(z)\ge k$.

If $a=w_y(0)>0$, then
$|w_y(z)|-\sgn(z)w_y(z)=0$ for $z>0$, while for $z<0$ it is at most
$2(w_y(0)-k|z|)_+$. Using $\phi(z)\le\phi(0)$, we obtain
\[
\E_z\bigl[|w_y(z)|-\sgn(z)w_y(z)\bigr]
\le 2\phi(0)\int_0^{a/k}(a-kt)\,dt
=\frac12w_y(0)^2.
\]
The same estimate holds when $w_y(0)\le0$, by reflection. Moreover,
the oddness of $m$ gives
\[
\E_G[\sgn(u\cdot G)\,u\cdot F(G)]
=\int (u\cdot v)m(u\cdot v)\,d\sigma(v)
=\int r\,m(r)\,d\sigma(v).
\]

As a function of $y\in u^\perp$, $w_y(0)$ is odd. Gaussian integration
by parts shows that its linear Hermite projection is $L(u)\cdot y$. Indeed, $\E_y\nabla_yw_y(0)=L(u)$, since
$v\cdot y$ has the same distribution as $bX$.
The remaining terms have degree at least three, and hence
\[
\E_yw_y(0)^2
\le |L(u)|^2+\frac13
\E_y|\nabla_yw_y(0)-L(u)|^2;
\]
see \cite[Ch.~2]{janson}. Both the function and its gradient are square
integrable by \eqref{hazard}.

By isotropy, the operator
\[
g\longmapsto\int g(v)(I_n-P_u)v\,d\sigma(v)
\]
from $L^2(\sigma)$ to $u^\perp$ has norm at most one. Applying it to the
centered gradient and using that $v\cdot y$ has variance $b^2$, we get
\[
\E_y|\nabla_yw_y(0)-L(u)|^2
\le\int r^2\Var(h(b|X|))\,d\sigma(v).
\]
Combining the estimates and integrating over $u$ proves the claim.	
\end{proof}

\begin{lemma}\label{comm}
With $g(b)=a(1)-a(b)$ one has
\begin{equation}\label{drift}
 \frac12\int |L(u)|^2\dd\sigma(u)\le\frac14\iint g(b)^2b^2 .
\end{equation}
\end{lemma}
\begin{proof}
Let $\mathcal P$ be the integral operator on $L^2(\sigma)$ with kernel
$\varepsilon(u,v)=(u\cdot v)^2$. By isotropy, $\mathcal P1=1$. Moreover,
for every Hilbert-space-valued function $\xi$,
\[
\langle\xi,\mathcal P\xi\rangle_{L^2(\sigma)}
=\sum_{i,j=1}^n
\left\|\int u_i u_j\,\xi(u)\,d\sigma(u)\right\|^2\ge0.
\]
Thus $\mathcal P$ is positive semidefinite.

Let $Y$ be an antisymmetric field that is square integrable with weight
$\varepsilon$, and put
\[
d(u)=\int\varepsilon(u,v)Y(u,v)\,d\sigma(v),
\qquad \Delta d(u,v)=d(u)-d(v).
\]
By antisymmetry and $\mathcal P1=1$,
\[
\iint\varepsilon\langle Y,\Delta d\rangle=2\|d\|_2^2,
\qquad
\iint\varepsilon\|\Delta d\|^2
=2\|d\|_2^2-2\langle d,\mathcal Pd\rangle_{L^2(\sigma)}.
\]
Expanding $\|Y-\Delta d\|^2$ therefore gives
\begin{equation}\label{sos}
	\frac12\iint\varepsilon\|Y\|^2-\|d\|_2^2
	=\frac12\iint\varepsilon\|Y-\Delta d\|^2
	+\langle d,\mathcal Pd\rangle_{L^2(\sigma)}\ge0.
\end{equation}

We apply \eqref{sos} in the space of real matrices with the
Hilbert--Schmidt norm. Set
\[
Y(u,v)=\frac{g(b)}{r^2}[P_u,P_v]\quad(r>0),
\qquad Y(u,v)=0\quad(r=0).
\]
This field is bounded and antisymmetric, since
$0\le g(b)\le k(1-b)\le kr^2$. If
$A_u=\int g(b)P_v\,d\sigma(v)$, then $d(u)=[P_u,A_u]$.
By isotropy and $g(b)=a(1)-a(b)$,
\[
(I_n-P_u)A_u u
=-\int (u\cdot v)a(b)(I_n-P_u)v\,d\sigma(v)
=-L(u).
\]
For a symmetric matrix $A$, its block decomposition relative to
$\mathbb Ru\oplus u^\perp$ gives
\[
\|[P_u,A]\|_{\mathrm{HS}}^2
=2|(I_n-P_u)Au|^2.
\]
Hence $\|d(u)\|_{\mathrm{HS}}^2=2|L(u)|^2$. We also have
$\|[P_u,P_v]\|_{\mathrm{HS}}^2=2r^2b^2$, so
\[
\varepsilon(u,v)\|Y(u,v)\|_{\mathrm{HS}}^2=2g(b)^2b^2.
\]
Substitution into \eqref{sos} yields
\[
\frac12\int|L(u)|^2\,d\sigma(u)
\le\frac14\iint g(b)^2b^2,
\]
as required.	
\end{proof}

\section{The angular estimate and the equality condition}\label{sec:end}
The preceding inequalities retain the same angular variables $r,b$.
Their combination leads to the following scalar estimate.

\begin{lemma}\label{scalar}
Let $0<b<1$ and $r=\sqrt{1-b^2}$. Then
\begin{equation}\label{udef}
 U(b):=\frac{D_0(r)-m(r)}{rb^2}+S(r)
       -\frac{\Var(h(b|X|))}{6b^2}-\frac{g(b)^2}{4r^2}
       >\frac1{10000}.
\end{equation}
\end{lemma}
\begin{proof}
Put
\[
c=\frac12+k^2-ka(1),\qquad
W(r)=D_0(r)-m(r)-cr(1-r^2).
\]
Then $W(0)=W(1)=W'(0)=0$. By $D_0'(r)=1/2+k^2b$ and
\eqref{price}, the derivative of $W'(r)$ with respect to
$b=\sqrt{1-r^2}$ is
\[
k\,\E\bigl[|X|(1-h'(b|X|))\bigr]-6cb.
\]
This is strictly decreasing in $b$ and positive at $b=0$, by
\eqref{hazard} and the bound $c>0.0288$ from Appendix~\ref{audit}.
Thus, as $r$ increases from $0$ to $1$, $W'$ first increases and then
decreases, with either part possibly absent. Since $W'(0)=0$ and
$\int_0^1W'(r)\,dr=0$, it follows that $W\ge0$. Consequently,
\[
\frac{D_0(r)-m(r)}{rb^2}\ge c.
\]

For a second bound, convexity of $a$ and $a'(0)=k^3$ give
$a(b)\ge k+k^3b$. Hence
\[
m'(r)-D_0'(r)
\ge k^2-\frac12-(k^2-k^4)\sqrt{1-r^2}.
\]
Integrating from $r$ to $1$, using $m(1)=D_0(1)$ and
\[
\int_r^1\sqrt{1-t^2}\,dt
\le\frac23(1-r)\sqrt{2(1-r)},
\]
and then dividing by $rb^2=r(1-r)(1+r)$, we obtain
\begin{equation}\label{dlower}
	\frac{D_0(r)-m(r)}{rb^2}\ge
	\max\left\{c,\,
	\frac{k^2-1/2-(k^2-k^4)(2b/3)\sqrt{2/(1+r)}}{r(1+r)}
	\right\}.
\end{equation}

Appendix~\ref{audit} also gives
\begin{equation}\label{slow}
	S(r)>0.0340+0.0086r^2+0.0029r^4,\qquad
	a(1)-k<0.591,\quad a'(1)<0.66.
\end{equation}
By convexity, $a(b)\ge k+k^3b$ and
$a(1)-a(b)\le a'(1)(1-b)$. Since $k^3>0.507$, it follows that
\begin{equation}\label{gupper}
	0\le g(b)\le
	\min\{0.591-0.507b,\;0.66(1-b)\}.
\end{equation}

Put $V_b=\Var(h(b|X|))/b^2$. For $x\ge z\ge0$,
\[
\frac{h(bx)-h(bz)}b=\int_z^x h'(bt)\,dt
\]
is nonnegative and nondecreasing in $b$. The independent-copy formula
for variance therefore shows that $V_b$ is nondecreasing.

To estimate $V_b$ near zero, set
$R_b(x)=(h(bx)-k)/b-k^2x$. Since $h'(0)=k^2$ and $0\le h''\le k$,
\[
0\le R_b(x)-R_b(z)\le\frac{kb}{2}(x^2-z^2)
\qquad(x\ge z\ge0).
\]
The independent-copy formula and the triangle inequality for standard
deviations give
\begin{equation}\label{varupper}
	\sqrt{V_b}\le k^2\sqrt{1-k^2}+\frac{kb}{\sqrt2}
	<0.385+0.565b.
\end{equation}

Appendix~\ref{audit} combines \eqref{dlower}--\eqref{varupper} with
certified upper bounds for $V_{j/32}$, $1\le j\le32$. The resulting
interval bounds in Table~\ref{tab:angles} give
$U(b)\ge1580/10^6>1/10000$ for $0<b<1$, proving \eqref{udef}.	
\end{proof}

\begin{proof}[Proof of Theorem~\ref{main}]
Since $J=|K|\mathcal Z_n(K)$, Proposition~\ref{vol} and
Lemma~\ref{entropy} give
\[
\log\mathcal Z_n(K)\ge
n+\iint r^2q(b)+\iint r^2b^2S(r)-\E H(F(G)).
\]
By Lemmas~\ref{energy} and \ref{comm}, the identity $\iint r^2=n$,
and $D_0(r)=r(1+q(b))$, we obtain
\[
\log\mathcal Z_n(K)\ge
\iint\left(r(D_0(r)-m(r))+r^2b^2S(r)
-\frac16r^2\Var(h(b|X|))-\frac14g(b)^2b^2\right).
\]
The integrand vanishes when $r=0$ or $r=1$. Indeed, $g(1)=0$,
$D_0(1)=m(1)=1$, and $\Var(h(0))=0$. For $0<r<1$, the integrand
equals $r^2b^2U(b)$. Lemma~\ref{scalar} therefore yields
\[
\log\mathcal Z_n(K)\ge\frac1{10000}\iint r^2b^2
=\frac{B}{10000}\ge0,
\]
which proves \eqref{deficit} and \eqref{sharp}.

Suppose that equality holds in \eqref{sharp}. Then $B=0$. Since
$(u,v)\mapsto(u\cdot v)^2(1-(u\cdot v)^2)$ is continuous and
nonnegative, it vanishes on
$\operatorname{supp}\sigma\times\operatorname{supp}\sigma$. Thus any
two distinct unoriented lines in the support are orthogonal. Isotropy
implies that these lines span $\mathbb R^n$, so there are exactly $n$
of them. Taking the second moment in each direction shows that each
line has mass one. By evenness, each endpoint has mass $1/2$.

It follows that $S_K$ is the surface area measure of a cube with the
same outer normals and side length $(|K|/2)^{1/(n-1)}$. By Minkowski's
uniqueness theorem \cite{schneider}, $K$ is a translate of this cube.
Undoing the normalization shows that the original body is a
parallelotope. Conversely, the cube computation and affine invariance
give equality for every parallelotope.	
\end{proof}

\appendix
\section{Rational bounds for the angular estimate}\label{audit}
We give the finite calculations used in Lemma~\ref{scalar}. All terminating
decimals in this appendix denote exact rationals. The supplementary file
\texttt{verify\_angle.py} implements the bounds below with the Python
standard library. It may be run with \texttt{python -B verify\_angle.py}
using Python~3.8 or later with assertions enabled. For each eighth of
$[0,1]$ it prints the lower bound in millionths and the zero-based index
of a cell attaining the smallest certificate value in that block.

\subsection*{Gaussian integrals}
Take $N=2048$. At $x=j/N$, $0\le j\le8N$, set $t=x^2/2$.
The terms of the series for $e^{-t}$ and for the primitive
$\int_0^xe^{-v^2/2}\dd v$ are respectively
\[
 \frac{(-t)^m}{m!},\qquad \frac{x(-t)^m}{(2m+1)m!}.
\]
Taylor's integral remainder gives upper bounds through $m=160$ and
lower bounds through $m=161$, also after integration in $v$. The
implementation bounds each term outwards in units of $10^{-48}$ by
integer division. To bound $\pi$ it uses
$\pi=16\arctan(1/5)-4\arctan(1/239)$ and the alternating arctangent
series through terms of indices $49$ and $50$ (starting at zero).
Integer square roots then bound $k$ and $\sqrt{\pi/2}$. Subtract the
primitive from the latter to enclose $I(x)=\int_x^\infty e^{-v^2/2}\dd v$.
Positive interval division encloses $h(x)=e^{-t}/I(x)$, and
$k(I(j/N)-I((j+1)/N))$ encloses the mass of $|X|$ on a mesh interval
when evaluated with the respective bounds.

For the logarithm in $f$, clip the argument $h/k$ to $[1,4]$ before
clipping its logarithm at $C$ (as $\log4>C$). For $1\le z\le4$ put
$y=(z-1)/(z+1)$. The lower approximation and its upper error bound are
\[
 2\sum_{j=0}^{31}\frac{y^{2j+1}}{2j+1},\qquad
 \frac{2y^{65}}{65(1-y^2)}.
\]
Both $h$ and $f$ are increasing on the positive half-line. Their
endpoint bounds on a mesh interval, multiplied by the interval mass,
enclose their integrals there. For $fH_2$ and $fH_4$ we use signed
interval multiplication with $H_2(x)=x^2-1$ and $H_4(x)=x^4-6x^2+3$.
We bound $a'(1)=\E[|X|h'(|X|)]$ with $h'=h(h-x)$. For a lower bound
on $p_C$, use the degree-$11$ Taylor polynomial for $e^{-C}$.

For completeness, $\sum_{j=0}^{64}32^j/j!>10^{13}$ gives
$e^{-32}<10^{-13}$. On $x\ge8$ we have $h(x)\le1+x$ and $f(x)\le6/5$.
The Gaussian tail contributions to $\E h(|X|)$ and $\E f(X)$ are each
smaller than $11e^{-32}$, and that to $a'(1)$ is smaller than $e^{-32}$.
For the signed moments the absolute tails are bounded by $1000e^{-32}$.
Indeed the integrals of $H_2,H_4$ against the unnormalized Gaussian
on $[8,\infty)$ are $8e^{-32}$ and $(8^3-3\cdot8)e^{-32}$, and both
polynomials are positive there. For a lower bound on $\E f(X)^2$ its
tail can be discarded. Combining these moment intervals gives
\begin{equation}\label{mom}
\begin{gathered}
 p_C V>0.0340,\quad p_C(V-A_2)>0.0086,\quad
 p_C(V-A_2-A_4)>0.0029,\\
 a(1)-k<0.591,\qquad a'(1)<0.66,\qquad
 1/2+k^2-ka(1)>0.0288 .
\end{gathered}
\end{equation}
At the additional nodes $t=j/32$, $1\le j\le32$, we enclose
$V_t$ by bounding the mean of $(h(t|X|)-k)/t$ from below and its
second moment from above. This random variable lies between zero and
$|X|$ by \eqref{hazard}. Its second-moment tail beyond $8$ is at most
$9e^{-32}$ by Gaussian integration by parts. Each resulting upper bound
for $V_t$ is rounded upwards to the next multiple of $10^{-6}$.

\subsection*{Enclosing the angle}
For $0\le i<2048$ take $x=i/2048$ and $y=(i+1)/2048$. For $x\le b\le y$
choose a lower bound $R_-$ for $\sqrt{1-y^2}$ and an upper bound $R_+$
for $\sqrt{1-x^2}$ by integer square roots on the $10^{-9}$ grid.
Use $0.0288$ for the first lower bound in \eqref{dlower}. Also compute
a lower bound $d$ for
\[
 0.13661-0.23135(2y/3)\sqrt{2/(1+R_-)}
\]
by rounding the last square root upwards. The rational bounds for $k$
above give $k^2-1/2>0.13661$ and $k^2-k^4<0.23135$. Thus if $d>0$,
we may increase the lower bound in \eqref{dlower} to the larger of
$0.0288$ and $d/(R_+(1+R_+))$.

Put $s=1-y^2$. Use $0.0340+0.0086s+0.0029s^2$ as the lower bound
for $S(r)$. By \eqref{gupper}, upper bounds for $g(b)^2/(4r^2)$ are
\[
 \frac{0.66^2(1-x)}{4(1+x)},\qquad
 \frac{(0.591-0.507x)^2}{4(1-y^2)}\quad(y<1).
\]
Take the smaller when both apply. For $V_b$ take the smaller of
$(0.385+0.565 y)^2$ and the certified upper bound at $t=\lceil32y\rceil/32$.
Subtracting the two losses with the coefficients in \eqref{udef} bounds
$U$ on the whole cell wherever $0<b<1$. In particular the first and
last cells bound the respective one-sided limits without division by zero.

\begin{table}[htbp]
\caption{Lower bounds for $U$ by blocks of $256$ cells. Each entry is
the floor of $10^6$ times the smallest certified lower bound in its block.}
\label{tab:angles}
\centering
\begin{tabular}{crr@{\qquad}crr}
\toprule
$b$ & Bound & Cell & $b$ & Bound & Cell\\
\midrule
$[0,1/8]$   &1580& 57 & $[4/8,5/8]$ & 6632&1188\\
$[1/8,2/8]$ &6112&256 & $[5/8,6/8]$ & 8952&1280\\
$[2/8,3/8]$ &8660&512 & $[6/8,7/8]$ &15007&1536\\
$[3/8,4/8]$ &7453&922 & $[7/8,1]$   &19765&1792\\
\bottomrule
\end{tabular}
\end{table}

To identify the bound used in the computation, let $D_i$ denote the lower
bound in \eqref{dlower} on $[x,y]$, and let $G_i$ and $\widehat V_i$ denote the
upper bounds obtained above for $g(b)^2/(4r^2)$ and $V_b$, respectively.
Since $y=(i+1)/2048$, the variance node $t=j/32$ has index
\[
 j=\lceil 32y\rceil=\lfloor i/64\rfloor+1.
\]
Thus the entry \texttt{vs[i//64]} in the zero-based list bounds $V_{j/32}$.
In \texttt{verify\_angle.py}, the quantities $D_i$, $s=1-y^2$, $G_i$ and
$\widehat V_i$ are denoted by \texttt{c}, \texttt{r2}, \texttt{loss} and
\texttt{variance}, respectively. By the definition of $U$ in
\eqref{udef} and the preceding bounds, for every $b\in[x,y]\cap(0,1)$
we have
\[
 U(b)\ge L_i,\qquad
 L_i=D_i+0.0340+0.0086s+0.0029s^2-G_i-\tfrac16 \widehat V_i .
\]
The program evaluates $L_i$ as the rational number \texttt{margin} and
checks $L_i>1/10000$ for each $0\le i<2048$. The smallest rounded lower
bound in Table~\ref{tab:angles} is $1580/10^6>1/10000$.
The endpoint pairs of normals themselves are evaluated in the proof of
Theorem~\ref{main} before division by $r^2b^2$.

\section*{\textbf{Acknowledgments}}
The authors developed the main ideas
and approach of this work and are responsible for the mathematical
results and proofs. ChatGPT 6.2 Astra was used as an assistive tool in
exploring some proof strategies, checking calculations, and improving
the language and presentation of the manuscript.


\begin{thebibliography}{99}
\bibitem{ZP19} D. Alonso-Guti\'{e}rrez, J. Bernués, and B. Gonz\'{a}lez Merino, \href{https://doi.org/10.1016/j.jmaa.2020.123875}{\textit{An extension of Berwald's inequality and its relation to Zhang's inequality}},
J. Math. Anal. Appl. \textbf{486} (2020), 123875.
\bibitem{ZP22} D. Alonso-Guti\'{e}rrez, J. Bernu\'{e}s, and B. Gonz\'{a}lez Merino, \href{https://doi.org/10.1007/978-3-030-36020-7_2}{\textit{Zhang's inequality for log-concave functions}},
in Geometric Aspects of Functional Analysis, Lecture Notes in Math., vol.~2256, Springer, 2020, 29--48.
\bibitem{ZP15} D. Alonso-Guti\'{e}rrez, C.~H. Jim\'{e}nez, and R. Villa, \href{https://doi.org/10.1016/j.aim.2013.01.013}{\textit{Brunn--Minkowski and Zhang inequalities for convolution bodies}},
Adv. Math. \textbf{238} (2013), 50--69.
\bibitem{ZP29} D. Alonso-Guti\'{e}rrez, E. Lucas Mar\'{\i}n, and J. Mart\'{\i}n Go\~{n}i, \href{https://doi.org/10.4153/S0008414X25101624}{\textit{A discrete approach to Zhang's projection inequality}},
Canad. J. Math. (2025), 1--47.
\bibitem{ZP34} D. Alonso-Guti\'{e}rrez and J. S\'{a}nchez-Loscertales, \href{https://arxiv.org/abs/2607.20018}{\textit{A discrete approach to the functional Zhang's projection inequality}},
arXiv:2607.20018 (2026).
\bibitem{ball} K. Ball, \href{https://doi.org/10.1112/jlms/s2-44.2.351}{Volume ratios and a reverse isoperimetric inequality},
\emph{J. London Math. Soc.} (2) \textbf{44} (1991), 351--359.
\bibitem{barthe} F. Barthe, \href{https://arxiv.org/abs/math/9705210}{\textit{On a reverse form of the Brascamp--Lieb inequality}},
Invent. Math. \textbf{134} (1998), 335--361.
\bibitem{bmmr} K.~J. B\"or\"oczky, E. Makai, Jr., M. Meyer, and S. Reisner,
\href{https://arxiv.org/abs/1507.01481}{\textit{On the volume product of planar polar convex bodies---lower estimates with stability}},
Studia Sci. Math. Hungar. \textbf{50} (2013), 159--198.
\bibitem{ZP14} K. Böröczky, \href{https://doi.org/10.1016/j.aim.2003.11.015}{\textit{The stability of the Rogers--Shephard inequality and of some related inequalities}},
Adv. Math. \textbf{190} (2005), 47--76.
\bibitem{bfh} K.~J. B\"or\"oczky, F. Fodor, and D. Hug,
\href{https://doi.org/10.1090/tran/7299}{\textit{Strengthened volume inequalities for $L_p$ zonoids of even isotropic measures}},
Trans. Amer. Math. Soc. \textbf{371} (2019), 505--548.
\bibitem{brenier} Y. Brenier, \href{https://doi.org/10.1002/cpa.3160440402}{\textit{Polar factorization and monotone rearrangement of vector-valued functions}},
Comm. Pure Appl. Math. \textbf{44} (1991), 375--417.
\bibitem{cnv} D. Cordero-Erausquin, B. Nazaret, and C. Villani,
\href{https://doi.org/10.1016/S0001-8708(03)00080-X}{\textit{A mass-transportation approach to sharp Sobolev and Gagliardo--Nirenberg inequalities}},
Adv. Math. \textbf{182} (2004), 307--332.
\bibitem{gardner} R.~J. Gardner, Geometric Tomography, 2nd ed.,
Cambridge University Press, Cambridge, 2006.
\bibitem{gz} R.~J. Gardner and G. Zhang,\textit{ Affine inequalities and radial mean bodies},
Amer. J. Math. \textbf{120} (1998), 505--528.
\bibitem{gp} A. Giannopoulos and M. Papadimitrakis,
\href{https://fourier.math.uoc.gr/~papadim/isotropic_surface_area.pdf}{\textit{Isotropic surface area measures}},
Mathematika \textbf{46} (1999), 1--13.
\bibitem{ZP27} J. Haddad, D. Langharst, E. Putterman, M. Roysdon, and D. Ye, \href{https://doi.org/10.1007/s00208-025-03271-x}{\textit{Affine isoperimetric inequalities for higher-order projection and centroid bodies}},
Math. Ann. \textbf{393} (2025), 1073--1121.
\bibitem{ZP26} J. Haddad and M. Ludwig, \href{https://doi.org/10.4310/jdg/1740137450}{\textit{Affine fractional Sobolev and isoperimetric inequalities}},
J. Differential Geom. \textbf{129} (2025), 695--724.
\bibitem{janson} S. Janson, \href{https://doi.org/10.1017/CBO9780511526169}{Gaussian Hilbert Spaces},
Cambridge Tracts in Mathematics, vol.~129, Cambridge University Press, Cambridge, 1997.
\bibitem{ZP23} D. Langharst, M. Roysdon, and A. Zvavitch, \href{https://doi.org/10.1112/plms.12477}{\textit{General measure extensions of projection bodies}},
Proc. Lond. Math. Soc. \textbf{125} (2022), 1083--1129.
\bibitem{ZP44} A.-J. Li, D. Xi, and G. Zhang, \href{https://doi.org/10.1016/j.aim.2016.09.007}{\textit{Volume inequalities of convex bodies from cosine transforms on Grassmann manifolds}},
Adv. Math. \textbf{304} (2017), 494--538.
\bibitem{ZP05} Y. Lin, \href{https://doi.org/10.1007/s11859-019-1399-1}{\textit{The reverse Petty projection inequality}},
Wuhan Univ. J. Nat. Sci. \textbf{24} (2019), 290--294.
\bibitem{ZP53} Y. Lin and S. Xing, \href{https://doi.org/10.1093/imrn/rnad218}{\textit{On the Gaussian projection inequalities}},
Int. Math. Res. Not. IMRN \textbf{2024} (2024), 5166--5211.
\bibitem{ZP40} E. Lutwak, \href{https://doi.org/10.1090/S0002-9947-1985-0766208-7}{\textit{Mixed projection inequalities}},
Trans. Amer. Math. Soc. \textbf{287} (1985), 91--105.
\bibitem{lyz} E. Lutwak, D. Yang, and G. Zhang, \href{https://doi.org/10.4310/jdg/1090347527}{\textit{$L_p$ affine isoperimetric inequalities}},
J. Differential Geom. \textbf{56} (2000), 111--132.
\bibitem{ZP03} E. Lutwak, D. Yang, and G. Zhang, \href{https://doi.org/10.1090/S0002-9947-01-02726-X}{\textit{A new affine invariant for polytopes and Schneider's projection problem}},
Trans. Amer. Math. Soc. \textbf{353} (2001), 1767--1779.
\bibitem{LYZSharp} E.~Lutwak, D.~Yang, and G.~Zhang, \emph{Sharp affine $L^p$ Sobolev inequalities}, J. Differential Geom. \textbf{62} (2002), 17--38. \bibitem{LYZ10}
E. Lutwak, D. Yang, and G. Zhang, \textit{Orlicz projection bodies}, Adv. Math. \textbf{223} (2010), 220-242.
\bibitem{mahler} K. Mahler, \textit{Ein Minimalproblem f\"ur konvexe Polygone},
Mathematica (Zutphen) B \textbf{7} (1938), 118--127.
\bibitem{ZP01} E. Makai, Jr. and H. Martini, \href{https://doi.org/10.1007/BF00181417}{\textit{The cross-section body, plane sections of convex bodies and approximation of convex bodies, I}},
Geom. Dedicata \textbf{63} (1996), 267--296.
\bibitem{ZP62} G. Maresch and F.~E. Schuster, \href{https://doi.org/10.1093/imrn/rnr035}{\textit{The sine transform of isotropic measures}},
Int. Math. Res. Not. IMRN \textbf{2012} (2012), 717--739.
\bibitem{ZP04} H. Martini and Z. Mustafaev, \href{https://doi.org/10.1155/2010/697954}{\textit{On isoperimetric inequalities in Minkowski spaces}},
J. Inequal. Appl. \textbf{2010} (2010), Article 697954, 18 pp.
\bibitem{petty61} C.~M. Petty, \textit{Surface area of a convex body under affine transformations},
Proc. Amer. Math. Soc. \textbf{12} (1961), 824--828.
\bibitem{petty71} C.~M. Petty, \textit{Isoperimetric problems}, Proc. Conf. Convexity and
Combinatorial Geometry (Norman, Oklahoma, 1971), University of Oklahoma,
Norman, Oklahoma, 1971, 26--41.
\bibitem{ZP39} C.~M. Petty, \href{https://doi.org/10.2140/pjm.1961.11.1535}{\textit{Centroid surfaces}},
Pacific J. Math. \textbf{11} (1961), 1535--1547.
\bibitem{reisner} S. Reisner, \href{https://doi.org/10.1007/BF01164009}{\textit{Zonoids with minimal volume-product}},
Math. Z. \textbf{192} (1986), 339--346.
\bibitem{ZP58} C.~A. Rogers and G.~C. Shephard, \href{https://doi.org/10.1007/BF01899997}{\textit{The difference body of a convex body}},
Arch. Math. \textbf{8} (1957), 220--233.
\bibitem{schneider} R. Schneider, Convex Bodies: The Brunn--Minkowski Theory,
2nd expanded ed., Cambridge University Press, Cambridge, 2014.
\bibitem{zhang} G. Zhang, \href{https://doi.org/10.1007/BF00182294}{\textit{Restricted chord projection and affine inequalities}},
Geom. Dedicata \textbf{39} (1991), 213--222.
\bibitem{ZP48} G. Zhang, \href{https://doi.org/10.4310/jdg/1214425451}{The affine Sobolev inequality},
\emph{J. Differential Geom.} \textbf{53} (1999), 183--202.
\end{thebibliography}
\end{document}